\documentclass[12pt,oneside]{article}
\usepackage[cp1251]{inputenc}
\usepackage[english,russian]{babel}
\usepackage{amsmath}
\usepackage{amssymb}
\usepackage{amsfonts,amsthm}
\usepackage{mathrsfs}
\usepackage{euscript}

\newtheoremstyle{theor}
  {3pt}
  {3pt}
  {\itshape}
  {}
  {\bfseries}
  {.}
  {.5em}
  {}

\newtheorem {theorem}    {Теорема}

\newtheorem {lemma}      {Лемма}

\newtheorem {remark}      {Замечание}

\newtheorem {problem}      {Проблема}

\newtheorem {proposition}      {Предложение}

\newtheorem {corollary}    {Следствие}

\newtheorem {example}    {Пример}

\newtheorem {definition}    {Определение}

\newcommand{\R}{\mathbb R}
\newcommand{\N}{\mathbb N}
\newcommand{\dd}{\,\mathrm d}
\newcommand{\norm}[1]{\left\|#1\right\|}

\newcommand{\T}{\mathcal T}

\begin{document}
\selectlanguage{english}
\makeatletter
\renewcommand{\theorem}{\@thm{\let\thm@swap\@gobble\th@plain}{theorem}{Theorem}}
\renewcommand{\lemma}{\@thm{\let\thm@swap\@gobble\th@plain}{lemma}{Lemma}}
\renewcommand{\remark}{\@thm{\let\thm@swap\@gobble\th@plain}{remark}{Remark}}
\renewcommand{\problem}{\@thm{\let\thm@swap\@gobble\th@plain}{problem}{Problem}}
\renewcommand{\proposition}{\@thm{\let\thm@swap\@gobble\th@plain}{proposition}{Proposition}}
\renewcommand{\corollary}{\@thm{\let\thm@swap\@gobble\th@plain}{corollary}{Corollary}}
\renewcommand{\example}{\@thm{\let\thm@swap\@gobble\th@plain}{example}{Example}}
\renewcommand{\definition}{\@thm{\let\thm@swap\@gobble\th@plain}{definition}{Definition}}
\makeatother

\begin{flushleft}
\end{flushleft}

\begin{center}
{\Large On Zalcman's Problem for Cubes of Variable Size}
\end{center}

\begin{center}
{\large Valery V. Volchkov, Vitaly V. Volchkov}
\end{center}

\begin{abstract}
We study a multidimensional analogue of Zalcman's problem of determining
a function from its integrals over squares of variable size.
We consider a family of cubes whose size is proportional to the distance
from their centers to the boundary of the original cube, and assume that
the integrals of the function over all cubes in this family vanish.
Uniqueness theorems are established for functions that are smooth up to
the boundary, as well as for functions of finite smoothness and integrable
functions satisfying certain decay conditions near the boundary.
For continuous functions on a square, we strengthen a well-known theorem
of K.W.~Thompson. We also obtain sufficient conditions for uniqueness in
$L^p$.  
\end{abstract}


\begin{center}
 {\bf\S~1. Introduction}
\end{center}

One of the classical problems of integral geometry, dating back to
the work of J.~Radon and D.~Pompeiu, is to determine conditions under
which a function is uniquely determined by its integrals over a given
family of sets. In the classical setting, the sets under consideration
are the images of a fixed set under Euclidean motions.
The connection between this problem, spectral synthesis, and convolution
equations has been studied by L.~Zalcman, L.~Brown, B.~Schreiber,
B.~Taylor, C.A.~Berenstein, and others (see the surveys~\cite{Zalcman survey 1}--\cite{Bagchi Sitaram} and the monographs~\cite{Kluw}--\cite{Birk}).

In the present paper, we study a problem of a different type, in which
the sets of integration vary not only in position but also in size,
depending on their distance from the boundary of the domain. In this
setting, the integrals cannot be represented as a convolution with a
single fixed kernel, which makes the direct application of harmonic
analysis methods difficult.

Let $S=[0,1]^2$, $S^\circ=(0,1)^2$, and, for $z\in S^\circ$, let
$S(z)$ be the largest square contained in $S$ that is centered at $z$
and has sides parallel to those of $S$.
For $0<\alpha\le1$, denote by $S_\alpha(z)$ the image of
$S(z)$ under the homothety with center $z$ and ratio $\alpha$.
Suppose that $f\in C(S)$ and
\begin{equation}\label{eq Zalc cond}
  \int_{S_\alpha(z)}f(u) d u=0\quad\text{for all}\quad
  z\in S^\circ.
\end{equation}
Does it follow that $f\equiv0$?

This problem was posed in 1972 and is known as Zalcman's problem
for squares of variable size. An affirmative answer for $\alpha=1$
and $\alpha=1/3$ was obtained by L.~Zalcman himself.
The case $\alpha=1/2$ was considered in the survey by
C.A.~Berenstein~\cite{Berenstein1973}.

In 1980, K.W.~Thompson and T.~Schonbek~\cite{thompson1980},
using geometric arguments, extended Zalcman's result to all parameter
values
$$\alpha=\dfrac{n}{n+2},\quad n\in\mathbb{N}.$$
In 1992, K.W.~Thompson~\cite{Thompson1992} gave an affirmative
answer to Zalcman's question for all $\alpha\in[3/4,\,1)$.
Geometric methods were subsequently employed by
N.V.~Feshchenko~\cite{Fesh2010} in the study of analogues of
condition~\eqref{eq Zalc cond} for equilateral triangles and
regular tetrahedra.

To the best of our knowledge, prior to the present work
Zalcman's question had remained open for all values
$\alpha\in(0,\,3/4)$ not belonging to the set
$\{n/(n+2): n\in\mathbb{N}\}$.

In this paper, we study multidimensional analogues of equation~\eqref{eq Zalc cond}
for a family of cubes whose size is proportional to the distance
from their centers to the boundary of the original cube.
We prove uniqueness theorems for functions that are smooth up to the
boundary, as well as for functions of finite smoothness and integrable
functions satisfying certain decay conditions near the boundary.
For continuous functions on a square, we extend Thompson's theorem
to the range $1/\sqrt3\le\alpha<1$.
We also obtain sufficient conditions for uniqueness in
$L^p$.  

Precise statements of the main results are given in \S~2.
Section~3 contains auxiliary results, namely lemmas on the boundary
behavior of functions, the partition of rectangular parallelepipeds,
and the iteration of a recurrence relation. Proofs of the main
theorems and additional uniqueness criteria are presented in
\S\S~4 and~5.

\begin{center}
 {\bf\S~2. Statements of the Main Results}
\end{center}

Let $n\in\N=\{1,2,\ldots\}$, $n\ge2$, $K=[-1,1]^n$, $K^\circ=(-1,1)^n$, and
$I_n=\{1,\ldots,n\}$. For $x=(x_1,\ldots,x_n)\in\R^n$, set
\[
 \norm{x}_\infty=\max_{i\in I_n}|x_i|;
 \qquad d(x)=1-\norm{x}_\infty\quad (x\in K).
\]
The quantity $d(x)$ is the distance from $x$ to the boundary of $K$
in the norm $\norm{\cdot}_\infty$.

Throughout the paper, we fix $\alpha\in(0,1)$.
For $y=(y_1,\ldots,y_n)\in K^\circ$, define
\[
 r(y)=\alpha d(y),\qquad
 Q(y)=\prod_{i=1}^{n}[y_i-r(y),y_i+r(y)].
\]
If $x\in Q(y)$, then
\[
 \norm{x}_\infty\le\norm{y}_\infty+\alpha d(y)
 =1-(1-\alpha)d(y)<1.
\]
Thus, $Q(y)\subset K^\circ$.

We denote by $|E|$ the Lebesgue measure of a measurable set
$E\subset\R^n$, and by $L^p(K)$ ($1\le p\le\infty$) the usual
Lebesgue space. As usual, we set $$C^\infty(K)=\bigcap_{m\ge0}C^m(K),$$ where
 $C^m(K)$
is the space of functions continuous on $K$ whose partial derivatives
in the interior of $K$ of all orders up to and including $m$
extend continuously to $K$.
 
For $f\in L^1(K)$, define the operator
\begin{equation}\label{operator}
 (\T_\alpha f)(y)=\int_{Q(y)}f(x)d x,\qquad y\in K^\circ.
\end{equation}
We also set
\begin{equation}\label{params}
 \beta=\frac{2\alpha}{1+\alpha},\qquad
 q=1-\beta=\frac{1-\alpha}{1+\alpha},\qquad
 \rho=\frac1{1+\beta},\qquad B=2^n-1.
\end{equation}
Note that $\beta,q,\rho\in(0,1)$.

We now state the main results of the paper.
\begin{theorem}\label{thdecay}
Let $f\in L^1(K)$ satisfy the equation
\begin{equation}\label{problem}
 (\T_\alpha f)(y)=0,\qquad y\in K^\circ 
\end{equation}
and suppose that, for some $s\ge0$ and $C>0$,
the inequality $$|f(x)|\le C d(x)^s$$ holds almost everywhere in $K^\circ$. If
\begin{equation}\label{rate}
 s>\frac{n \ln B}{\ln(1+\beta)}-1,
\end{equation}
then $f=0$ almost everywhere on $K$.
\end{theorem}

\begin{theorem}\label{thregular}
Let $f\in C^m(K)$ for some integer
\begin{equation}\label{finite}
 m\ge\frac{n \ln B}{\ln(1+\beta)} -1
\end{equation}
and suppose that condition \eqref{problem} holds. Then $f\equiv0$ on $K$.
\end{theorem}

\begin{theorem}\label{thlp}
Let $n=2$ and suppose that \eqref{problem} holds. Then $f=0$
in each of the following cases:
\begin{enumerate}
\item [1)] $f\in C(K)$ and $1/\sqrt3\le\alpha<1$;
\item [2)] $f\in L^p(K)$, $1<p<\infty$, and, with $\eta=1-1/p$,
the following inequality holds:
\begin{equation}\label{lpintro}
 \left(1+\left(\frac{1-\alpha}{1+\alpha}\right)^\eta\right)
 \left(1+\left(\frac{1+\alpha}{1+3\alpha}\right)^\eta\right)
 \le2;
\end{equation}
\item [3)] $f\in L^\infty(K)$ and $1/\sqrt3<\alpha<1$.
\end{enumerate}
\end{theorem}

The proofs of Theorems~\ref{thdecay}--\ref{thlp} are based on
partitioning rectangular parallelepipeds into cubes of the prescribed
family and analyzing the resulting recurrence relation for a
multidimensional antiderivative.

\begin{center}
 {\bf\S~3. Auxiliary Results}
 \end{center}

\begin{lemma}\label{boundary}
If $f\in C(K)$ satisfies \eqref{problem}, then
$f(\xi)=0$ for all $\xi\in\partial K$.
\end{lemma}
\begin{proof}
Fix $\xi\in\partial K$ and set $y=t\xi$, $0<t<1$.
Then $\norm{y}_\infty=t$, $r(y)=\alpha(1-t)$, and for $x\in Q(y)$ we have
\[
 \norm{x-\xi}_\infty\le\norm{x-y}_\infty+\norm{y-\xi}_\infty
 \le(1+\alpha)(1-t).
\]
Consequently, as $t\to 1$, the cube $Q(y)$ shrinks to the point
$\xi$. It follows from \eqref{problem}, together with the identity
$|Q(y)|=(2\alpha(1-t))^n>0$, that
\begin{align*}
 |f(\xi)|&=\left|\frac1{|Q(y)|}\int_{Q(y)}
                 (f(\xi)-f(x))\dd x\right|\\
 &\le\sup_{\substack{x\in K\\
       \norm{x-\xi}_\infty\le(1+\alpha)(1-t)}}|f(\xi)-f(x)|
 \longrightarrow0\qquad(t\to 1).
\end{align*}
Hence $f(\xi)=0$.
\end{proof}

In particular, for such a function we have
\begin{equation}\label{boundarymod}
 \omega_f(\delta):=\sup_{\substack{x\in K\\d(x)\le\delta}}
 |f(x)|\longrightarrow0\qquad(\delta\to 0).
\end{equation}
Indeed, for each point $x\in K$ there exists a point
$\xi\in\partial K$ such that $$\norm{x-\xi}_\infty=d(x)$$
(it suffices to replace one coordinate of maximal absolute value
by $1$ or $-1$). Since $f(\xi)=0$, the assertion follows from
the uniform continuity of $f$ on $K$.

\begin{lemma}\label{flat}
Let $m\in\N\cup\{0\}$ and suppose that $f\in C^m(K)$ satisfies
\eqref{problem}. Then
\begin{equation}\label{jets}
 \partial^\gamma f(\xi)=0\quad
 (\xi\in\partial K,\ |\gamma|\le m).
\end{equation}
Here $\gamma=(\gamma_1,\ldots,\gamma_n)$ is a multi-index with
nonnegative integer components,
$|\gamma|=\sum_{i=1}^n\gamma_i$, and
$\partial^\gamma=\partial_{x_1}^{\gamma_1}\cdots
\partial_{x_n}^{\gamma_n}$. Moreover,
\begin{equation}\label{flatestimate}
 \sup_{\substack{x\in K^\circ\\0<d(x)\le\delta}}
 \frac{|f(x)|}{d(x)^m}\longrightarrow0\qquad(\delta\to 0).
\end{equation}
In particular, there exists $C_m>0$ such that
$|f(x)|\le C_m d(x)^m$ for $x\in K^\circ$.
\end{lemma}
\begin{proof}
For $m=0$, the assertions follow from Lemma~\ref{boundary}
and \eqref{boundarymod}. Let $m\ge1$.
We first consider the relative interior of the face $x_1=1$.
Set $u=1-x_1$, $z=(x_2,\ldots,x_n)$, and
$G(u,z)=f(1-u,z)$. Then $G(0,z)=0$ for
$z\in(-1,1)^{n-1}$.

We prove by induction on $k=1,\ldots,m$ that
$\partial_u^kG(0,z)=0$. Suppose that
$\partial_u^jG(0,z)=0$ for $0\le j<k$ and for all such $z$.
By Taylor's formula with integral remainder, we have
\[
 G(u,z)=u^k H_k(u,z),\qquad
 H_k(u,z)=\frac1{(k-1)!}\int_0^1(1-v)^{k-1}
                           \partial_u^k G(vu,z)\dd v.
\]
This formula also holds with the initial point $u=0$ on the boundary:
one may pass to the limit in the formula on an interior segment
by continuity of the derivatives of orders up to $k$.
The function $H_k$ is continuous in a relative neighborhood of
each point $(0,z)$ of the face under consideration, and
$H_k(0,z)=\partial_u^kG(0,z)/k!$.

Fix $z^0\in(-1,1)^{n-1}$ and take
$y=(1-\delta,z^0)$, where
$0<\delta<1-\norm{z^0}_\infty$ (the same maximum norm is used
for $(n-1)$-dimensional vectors). Then
$\norm{y}_\infty=1-\delta$, and for $x\in Q(y)$,
\[
 (1-\alpha)\delta\le u\le(1+\alpha)\delta,\qquad
 \norm{z-z^0}_\infty\le\alpha\delta.
\]
It follows from \eqref{problem} that $$\int_{Q(y)}u^k H_k(u,z)d x=0.$$
Since $u^k>0$ on $Q(y)$, we obtain
\begin{align*}
 |H_k(0,z^0)|
 &\le\frac{\int_{Q(y)}u^k|H_k(0,z^0)-H_k(u,z)|\dd x}
               {\int_{Q(y)}u^k\dd x}\\
 &\le\sup_{x\in Q(y)}|H_k(0,z^0)-H_k(u,z)|
 \longrightarrow0\qquad(\delta\to 0).
\end{align*}
Therefore, $\partial_u^kG(0,z^0)=0$, which completes the induction.

Let us explain the passage to mixed derivatives. If $0\le k<m$,
the continuous extension of $\partial_u^kG$ to the face has
tangential derivatives of orders up to $m-k$, which agree with
the corresponding restrictions of the mixed derivatives.
Indeed, for a line segment in the tangential coordinate direction
$z_i$, $1\le i\le n-1$, contained in $(-1,1)^{n-1}$, the
fundamental theorem of calculus gives, for $u>0$,
\[
 \partial_u^kG(u,z+he_i)-\partial_u^kG(u,z)
 =\int_0^h\partial_{z_i}\partial_u^kG(u,z+ve_i)d v,
\]
where $e_i$ is the $i$th coordinate unit vector in
$\R^{n-1}$. As $u\to 0$, both sides have limits by continuity
of the derivatives on the corresponding compact rectangle.
Dividing the limiting identity by $h$ and letting $h\to0$
establishes the assertion for one derivative. Repeating the argument
establishes it for derivatives of all orders up to $m-k$.
Since the traces of the normal derivatives on the face vanish
identically, all their tangential derivatives vanish as well.
This yields \eqref{jets} in the relative interior of the face $x_1=1$.

Permutations of coordinates and reflections in coordinate hyperplanes
preserve the family of cubes $Q(y)$ and Lebesgue measure, so the
same proof applies to every face.
Every boundary point is a limit of points in the relative interior
of some face. The continuity of the derivatives thus yields
\eqref{jets} on the entire boundary of $K$.

To prove \eqref{flatestimate}, for $x\in K^\circ$ choose an index
$i$ such that $|x_i|=\norm{x}_\infty$.
Let $\xi$ be obtained from~$x$ by replacing $x_i$ by
$\sigma\in\{-1,1\}$ of the same sign (if $x_i=0$, take
$\sigma=1$). Then $\xi\in\partial K$ and
$|x_i-\sigma|=d(x)$. By \eqref{jets} and Taylor's formula
along the segment $[\xi,x]$,
\[
 |f(x)|\le\frac{d(x)^m}{m!}
 \sup_{v\in[\xi,x]}|\partial_{x_i}^m f(v)|.
\]
For $v\in[\xi,x]$, we have $d(v)\le d(x)$.
All derivatives of order $m$ are continuous on $K$ and vanish
on $\partial K$. Therefore, the quantity
\[
 M_m(\delta)=\max_{i\in I_n}
 \sup_{\substack{v\in K\\d(v)\le\delta}}
 |\partial_{x_i}^m f(v)|
\]
tends to zero as $\delta\to 0$ (see the proof of \eqref{boundarymod}).
Consequently, for $0<d(x)\le\delta$, we have
$$|f(x)|/d(x)^m\le M_m(\delta)/m!,$$ which proves
\eqref{flatestimate}. The boundedness of the derivatives on $K$
also implies the last assertion of the lemma.
\end{proof}
Reflections in coordinate hyperplanes preserve condition
\eqref{problem}. More precisely, if
$\sigma=(\sigma_1,\ldots,\sigma_n)\in\{-1,1\}^n$ and
$R_\sigma x=(\sigma_1x_1,\ldots,\sigma_nx_n)$, then
$R_\sigma Q(y)=Q(R_\sigma y)$, and the absolute value of the
Jacobian determinant of the reflection is one. Hence the function
$f\circ R_\sigma$ also satisfies \eqref{problem}.
All the smoothness, integrability, and boundary decay conditions
used in the theorems are invariant under these reflections.
It therefore suffices to establish uniqueness on
$K_+=[0,1]^n$.

Set $D=[0,1)^n$. For $x\in D$, introduce the notation
\begin{equation}\label{thdef}
 t=\max_{i\in I_n}x_i,\qquad d=d(x)=1-t,\qquad h=\beta d.
\end{equation}
Here $[a]$ denotes the integer part of a real number $a$.

\begin{lemma}\label{rect}
Let $f\in L^1(K)$ satisfy \eqref{problem}.
For $x\in D$ and $i\in I_n$, set
\[
 m_i=\left [\frac{t-x_i}{h}\right]+1,\qquad
 z_i=x_i+m_i h.
\]
Then
\begin{equation}\label{zprops}
 t<z_i\le t+h<1,\qquad z_i-x_i\ge h\quad(i\in I_n)
\end{equation}
and
\begin{equation}\label{rectzero}
 \int_{\prod_{i=1}^n[x_i,z_i]} f(u)d u=0.
\end{equation}
\end{lemma}
\begin{proof}
Since $t-x_i\ge0$, the numbers $m_i$ are positive integers.
The inequality $m_i-1\le(t-x_i)/h<m_i$ implies that
\[
 x_i+(m_i-1)h\le t<x_i+m_i h=z_i.
\]
Hence $t<z_i\le t+h$. Moreover,
$t+h=t+\beta(1-t)<1$ and $z_i-x_i=m_i h\ge h$.
This proves \eqref{zprops}.

Choose $i_0\in I_n$ with $x_{i_0}=t$. Then $m_{i_0}=1$.
Partition the parallelepiped $\prod_i[x_i,z_i]$ into the cubes
\[
 C_\ell=\prod_{i=1}^n[x_i+\ell_i h,x_i+(\ell_i+1)h],
 \qquad 0\le\ell_i<m_i,\quad\ell_i\in\mathbb Z,
\]
where $\ell=(\ell_1,\ldots,\ell_n)$.
Let $v_i=x_i+\ell_i h$ be the coordinates of the lower vertex
of the cube $C_\ell$, and let $y_i=v_i+h/2$ be the coordinates
of its center. For all $i\in I_n$, we have
\[
 0\le v_i\le x_i+(m_i-1)h\le t,
 \qquad v_{i_0}=t,
\]
since $\ell_{i_0}=0$. Consequently,
$\norm{y}_\infty=t+h/2<1$. From \eqref{params} and \eqref{thdef},
we obtain
\[
 \alpha(1-\norm{y}_\infty)
 =\alpha(d-h/2)
 =\alpha d\left(1-\frac\beta2\right)
 =\frac{\alpha d}{1+\alpha}=\frac h2.
\]
Thus, $C_\ell=Q(y)$. By condition \eqref{problem},
the integral of $f$ over each such cube vanishes.
Since the cubes cover the parallelepiped and any two distinct cubes
intersect only in a set of measure zero, we obtain
\eqref{rectzero}.
\end{proof}

In what follows, let $f\in L^1(K)$ satisfy \eqref{problem}.
For each $x\in K_+$, set
$E_x=\prod_{i=1}^n[x_i,1]$ and define the function
\begin{equation}\label{primitive}
 F(x)=\int_{E_x}f(u)d u.
\end{equation}
 
For $x\in D$ and $J\subset I_n$, denote by $x^J$
the point whose $i$th coordinate is $z_i$ if $i\in J$
and~$x_i$ if $i\notin J$. Here the numbers $z_i$ are determined
by the original point $x$ as in Lemma~\ref{rect}. In particular,
$x^\varnothing=x$, and \eqref{zprops} implies that $x^J\in D$.

\begin{lemma}\label{primitivelemma}
Let $f\in L^1(K)$ satisfy \eqref{problem}.
Then the function $F$ is continuous on $K_+$, vanishes
for $x\in K_+\setminus D$, and satisfies the relation
\begin{equation}\label{recursion}
 F(x)=\sum_{\varnothing\ne J\subset I_n}(-1)^{|J|+1}F(x^J),
 \qquad x\in D.
\end{equation}
In the sum, $|J|$ denotes the cardinality of $J$.
If $F\equiv0$ on $D$, then $f=0$ almost everywhere on~$K_+$.
\end{lemma}
\begin{proof}
As $x^{(k)}\to x$ in $K_+$, the indicator functions $\chi_{E_{x^{(k)}}}$
converge to $\chi_{E_x}$ almost everywhere (the only possible
exceptions are points on the hyperplanes $u_i=x_i$).
By the Lebesgue dominated convergence theorem, $F(x^{(k)})\to F(x)$.
If at least one coordinate satisfies $x_i=1$, then $|E_x|=0$,
and hence $F(x)=0$.

For $0\le x_i<z_i<1$, the following identity holds almost
everywhere on $[0,1]$:
\[
 \chi_{[x_i,z_i]}=\chi_{[x_i,1]}-\chi_{[z_i,1]}.
\]
Multiplying these $n$ identities, expanding the product, and
integrating against $f$ over $K_+$, we find
\[
 \int_{\prod_i[x_i,z_i]} f(u) d u
 =\sum_{J\subset I_n}(-1)^{|J|}F(x^J).
\]
By \eqref{rectzero}, the left-hand side is zero.
Isolating the term corresponding to $J=\varnothing$ yields
\eqref{recursion}. The right-hand side consists of $B$ terms.

Now suppose that $F\equiv0$ on $D$. Then $F\equiv0$ on $K_+$,
since it also vanishes on $K_+\setminus D$.
For an arbitrary parallelepiped
$$P=\prod_i[a_i,b_i]\subset K_+,\qquad a_i<b_i,$$
denote by $a^J$ its vertex with coordinates $b_i$ for $i\in J$
and $a_i$ for $i\notin J$. Expanding the product of indicator
functions in the same manner, we obtain
\[
 \int_P f(u)d u=\sum_{J\subset I_n}(-1)^{|J|}F(a^J)=0.
\]
In particular, this holds for all sufficiently small cubes
centered at points of $(0,1)^n$.
By the Lebesgue differentiation theorem, $f=0$ almost everywhere
on $(0,1)^n$, and thus on $K_+$, since its boundary
has measure zero.
\end{proof}

In passing from $x\in D$ to $x^J$ with nonempty $J\subset I_n$,
no coordinate decreases, while each coordinate that changes increases
by at least $\beta d(x)$ and becomes strictly greater than the
previous maximum of the coordinates.
In particular, $d(x^J)<d(x)$.

\begin{lemma}\label{block}
Let $x^{(0)}\in D$ and
$x^{(j+1)}=(x^{(j)})^{J_j}$, where
$\varnothing\ne J_j\subset I_n$, $j=0,\ldots,n-1$.
Then
\begin{equation}\label{contraction}
 d(x^{(n)})\le\rho d(x^{(0)}).
\end{equation}
\end{lemma}
\begin{proof}
Set $t_j=\max_{i\in I_n}x_i^{(j)}$ and
$d_j=1-t_j$. The quantities $t_j$ increase, while $d_j$ decrease.
Choose $i_0$ such that $x_{i_0}^{(0)}=t_0$.

If the coordinate with index $i_0$ changes at least once,
let $j$ be the index of the first such transition.
Before the transition $x_{i_0}^{(j)}=t_0$, whereas afterwards
$x_{i_0}^{(j+1)}\ge t_0+\beta d_j$.
Since the coordinates are nondecreasing and $d_j\ge d_n$, we obtain
\[
 t_n\ge t_0+\beta d_j\ge t_0+\beta d_n,
 \qquad (1+\beta)d_n\le d_0.
\]

If, on the other hand, the coordinate with index $i_0$ does
not change during any of the $n$ transitions, then by the
pigeonhole principle some other coordinate changes at least twice:
at least one coordinate changes at each step, and there are
only $n-1$ possible indices. After its first change, this coordinate
is strictly greater than $t_0$. If $j$ is the index of its second
change, then afterwards it is strictly greater than
$t_0+\beta d_j$. Consequently,
$$t_n>t_0+\beta d_j\ge t_0+\beta d_n$$ and
$(1+\beta)d_n<d_0$. In both cases we obtain
\eqref{contraction}, where $\rho$ is defined in \eqref{params}.
\end{proof}

\begin{corollary}\label{longpath}
For any sequence of $k$ transitions as in Lemma~\ref{block},
the following inequality holds:
\begin{equation}\label{longcontraction}
 d(x^{(k)})\le\rho^{[k/n]}d(x^{(0)}).
\end{equation}
\end{corollary}
\begin{proof}
Write $k=n\ell+j$, where $0\le j<n$. Applying
Lemma~\ref{block} successively to $\ell$ groups of~$n$
transitions, we obtain $d(x^{(n\ell)})\le\rho^\ell d(x^{(0)})$.
The remaining $j$ transitions do not increase the distance to
the boundary.
\end{proof}

\begin{lemma}\label{iter}
Let $F\colon D\to\mathbb C$ satisfy \eqref{recursion}.
Suppose that, for some $\gamma>0$, the following conditions hold:
\[
 |F(x)|\le C_F d(x)^\gamma\quad(x\in D),\qquad B^n\rho^\gamma<1,
\]
where $C_F>0$. Then $F\equiv0$ on $D$.
If $B^n\rho^\gamma=1$, the same conclusion holds under the
condition $$F(x)=o(d(x)^\gamma)$$ uniformly as $d(x)\to0$.
\end{lemma}
\begin{proof}
From \eqref{recursion}, we obtain
\[
 |F(x)|\le B\max_{\varnothing\ne J\subset I_n}|F(x^J)|.
\]
The maximum is attained since the index set is finite.
At each step, choose a point at which the maximum is attained.
This gives a sequence $x^{(0)}=x,x^{(1)},\ldots$ such that
\begin{equation}\label{itermax}
 |F(x)|\le B^k|F(x^{(k)})|\qquad(k\in\N).
\end{equation}
For $k=n\ell$, it follows from \eqref{longcontraction} that
\[
 |F(x)|\le C_F B^{n\ell}d(x^{(n\ell)})^\gamma
 \le C_F d(x)^\gamma(B^n\rho^\gamma)^\ell.
\]
If $B^n\rho^\gamma<1$, the right-hand side tends to zero
as $\ell\to\infty$.

In the case of equality, for any $\varepsilon>0$ there
exists $\delta>0$ such that $|F(u)|\le\varepsilon d(u)^\gamma$
whenever $u\in D$ and $d(u)<\delta$.
For sufficiently large $\ell$, this inequality applies to
$u=x^{(n\ell)}$ (see~\eqref{longcontraction}). Thus,
$$|F(x)|\le\varepsilon d(x)^\gamma(B^n\rho^\gamma)^\ell
=\varepsilon d(x)^\gamma.$$ Since $\varepsilon$ is arbitrary,
we obtain $F(x)=0$. This proves the lemma.
\end{proof}

For $x\in D$ and $\eta>0$, set
\begin{equation}\label{weights}
 d_i=1-x_i\quad(i\in I_n),\qquad
 W_\eta(x)=\prod_{i=1}^n d_i^\eta,\qquad
 G_\eta(x)=\frac{|F(x)|}{W_\eta(x)}.
\end{equation}
Here $d(x)=\min_{i\in I_n}d_i$, and $W_\eta(x)>0$ on $D$.
In particular, $W_1(x)=|E_x|$.

\begin{lemma}\label{LpLemma}
Let $F$ be defined by \eqref{primitive}.
\begin{enumerate}
\item [1)] If $f\in L^p(K)$, $1<p<\infty$, then for
$\eta=1-1/p$ the function $G_\eta$ is bounded on $D$, and
\begin{equation}\label{Lpweight}
 \sup_{\substack{x\in D\\d(x)\le\delta}}G_\eta(x)
 \longrightarrow0\qquad(\delta\to 0).
\end{equation}
\item [2)] If $f\in C(K)$ satisfies \eqref{problem}, then
the same properties hold for $\eta=1$.
\item [3)] If $f\in L^\infty(K)$, then $G_1$ is bounded on $D$.
\end{enumerate}
\end{lemma}
\begin{proof}
For $1<p<\infty$, H\"older's inequality gives
\[
 |F(x)|\le\left(\int_{E_x}|f(u)|^pd u\right)^{1/p}
 |E_x|^{1-1/p}
 =W_\eta(x)\left(\int_{E_x}|f(u)|^pd u\right)^{1/p}.
\]
Hence $G_\eta(x)\le\norm{f}_{L^p(K)}$.
For $u\in E_x$, we have $u_i\ge x_i\ge0$ for all $i$, and therefore
$d(u)\le d(x)$. Consequently, if $d(x)\le\delta$, then
\[
 G_\eta(x)^p\le\int_{\{u\in K:\,d(u)\le\delta\}}|f(u)|^pd u.
\]
The right-hand side tends to zero as $\delta\to 0$ by the
Lebesgue dominated convergence theorem.
This proves \eqref{Lpweight}.

If $f\in C(K)$ satisfies \eqref{problem}, then
\[
 G_1(x)\le\sup_{u\in E_x}|f(u)|\le\omega_f(d(x)),
\]
and the desired properties follow from \eqref{boundarymod}.
Finally, for $f\in L^\infty(K)$, the estimate
$|F(x)|\le\norm{f}_{L^\infty(K)}|E_x|$ yields
$G_1(x)\le\norm{f}_{L^\infty(K)}$.
\end{proof}

\begin{lemma}\label{weightestimate}
For any $\eta>0$ and $x\in D$, the following inequality holds:
\begin{equation}\label{eqAA}
 \sum_{\varnothing\ne J\subset I_n}
 \frac{W_\eta(x^J)}{W_\eta(x)}
 \le A_{n,\eta},\qquad
 A_{n,\eta}=(1+q^\eta)(1+\rho^\eta)^{n-1}-1.
\end{equation}
\end{lemma}
\begin{proof}
Let $d_i'=1-z_i$, where the numbers $z_i$ are determined by
$x$ as in Lemma~\ref{rect}. By \eqref{zprops},
\[
 qd(x)\le d_i'<d(x),\qquad d_i-d_i'\ge\beta d(x).
\]
If $d_{i_0}=d(x)$, then $x_{i_0}=t$, $m_{i_0}=1$, and
$d_{i_0}'=d(x)-h=qd(x)$. Hence
$d_{i_0}'/d_{i_0}=q$. For all other indices, we have
\[
 \frac{d_i'}{d_i}\le\frac{d_i'}{d_i'+\beta d(x)}
 <\frac{1}{1+\beta}=\rho.
\]

The definition of $x^J$ and \eqref{weights} imply that
\[
 \frac{W_\eta(x^J)}{W_\eta(x)}
 =\prod_{i\in J}\left(\frac{d_i'}{d_i}\right)^\eta.
\]
Expanding the product of $n$ binomials, we obtain
\[
 \sum_{\varnothing\ne J\subset I_n}
 \frac{W_\eta(x^J)}{W_\eta(x)}
 =\prod_{i=1}^n\left(1+\left(\frac{d_i'}{d_i}\right)^\eta\right)-1.
\]
One of the factors in the product on the right-hand side equals
$1+q^\eta$, while the others do not exceed $1+\rho^\eta$.
This yields
\eqref{eqAA}.
\end{proof}

\begin{lemma}\label{weighted}
Suppose that $F$ satisfies \eqref{recursion} and that
$G_\eta$ is bounded on $D$ for some $\eta>0$. If either
$A_{n,\eta}<1$, or $A_{n,\eta}=1$ and \eqref{Lpweight} holds,
then $F\equiv0$ on $D$.
\end{lemma}
\begin{proof} Using
 \eqref{recursion}
and \eqref{eqAA}, we obtain
\begin{align*}
 G_\eta(x)&\le\sum_{\varnothing\ne J\subset I_n}
     \frac{W_\eta(x^J)}{W_\eta(x)}G_\eta(x^J)\\
 &\le A_{n,\eta}\max_{\varnothing\ne J\subset I_n}G_\eta(x^J).
\end{align*}
Choosing at each step a point at which the maximum is attained,
we obtain after $k$ transitions
$$G_\eta(x)\le A_{n,\eta}^k G_\eta(x^{(k)}).$$
If $A_{n,\eta}<1$, the right-hand side tends to zero
by the boundedness of $G_\eta$.

If $A_{n,\eta}=1$, then
$G_\eta(x)\le G_\eta(x^{(k)})$. By \eqref{longcontraction},
$d(x^{(k)})\to0$ as $k\to\infty$, so \eqref{Lpweight}
implies that $G_\eta(x^{(k)})\to0$.
In both cases $G_\eta(x)=0$, and hence $F(x)=0$.
\end{proof}

\begin{center}
 {\bf\S~4. Proofs of the Main Theorems}
\end{center}

\begin{proof}[Proof of Theorem~\ref{thdecay}]
By reflection symmetry, it suffices to prove the assertion on $K_+$.
For $x\in D$, we have $d(u)\le d(x)$ whenever $u\in E_x$.
Moreover,
$$|E_x|=\prod_{i=1}^n(1-x_i)\le d(x),$$
since each factor is at most one, and the smallest equals $d(x)$.
Thus,
\[
 |F(x)|\le\int_{E_x}|f(u)|d u
 \le C d(x)^s |E_x|\le C d(x)^{s+1}.
\]
Apply Lemma~\ref{iter} with $\gamma=s+1$.
By \eqref{params}, the condition $B^n\rho^{s+1}<1$
is equivalent to
$$n\ln B-(s+1)\ln(1+\beta)<0,$$ i.e., to \eqref{rate}.
Consequently, $F\equiv0$ on $D$, and Lemma~\ref{primitivelemma}
implies that $f=0$ almost everywhere on~$K_+$.
Applying the same argument to the reflected functions completes
the proof.
\end{proof}

\begin{proof}[Proof of Theorem~\ref{thregular}]
If $f\in C^m(K)$, then by Lemma~\ref{flat},
$$|f(x)|\le C_m d(x)^m$$ for $x\in K^\circ$.
If the inequality \eqref{finite} is strict, Theorem~\ref{thdecay}
applies with $s=m$. If equality holds in \eqref{finite}, then
by \eqref{flatestimate}, for any $\varepsilon>0$ and sufficiently
small $d(x)$,
$|f(u)|\le\varepsilon d(u)^m$ for almost all $u\in E_x$,
since $d(u)\le d(x)$. Hence
$|F(x)|\le\varepsilon d(x)^{m+1}$, i.e.,
$F(x)=o(d(x)^{m+1})$ uniformly as $d(x)\to0$.
In this case, the second part of Lemma~\ref{iter} applies
with $\gamma=m+1$. In both cases, we obtain $f=0$ almost
everywhere on $K$ (see Lemma~\ref{primitivelemma}).
Since $f$ is continuous on $K$, it vanishes throughout $K$.
\end{proof}
\begin{corollary}\label{support}
Let $f\in L^1(K)$ satisfy \eqref{problem} and suppose that,
for some $\delta_0>0$, it vanishes almost everywhere in the
boundary layer $\{x\in K:d(x)<\delta_0\}$. Then $f=0$
almost everywhere on $K$.
\end{corollary}
\begin{proof}
For $x\in D$ with $d(x)<\delta_0$, the entire parallelepiped $E_x$
lies in the specified layer, since $d(u)\le d(x)$ for $u\in E_x$.
Consequently, $F(x)=0$. For an arbitrary point $x\in D$,
construct the sequence of points in the proof of Lemma~\ref{iter}
for which \eqref{itermax} holds.
By \eqref{longcontraction}, after finitely many transitions
we have $d(x^{(k)})<\delta_0$, and therefore
$|F(x)|\le B^k|F(x^{(k)})|=0$.
It remains to apply Lemma~\ref{primitivelemma}.
\end{proof}
 
\begin{proof}[Proof of Theorem~\ref{thlp}]
By \eqref{params} and \eqref{eqAA}, the condition
$A_{2,1}\le1$ is equivalent to the inequality $\alpha\ge1/\sqrt3$.
Furthermore, if $1<p<\infty$ and $\eta=1-1/p$, the condition
$A_{2,\eta}\le1$ is equivalent to inequality~\eqref{lpintro}.
Applying Lemmas~\ref{LpLemma}, \ref{weighted}, and
\ref{primitivelemma}, we obtain the assertion of the theorem.
\end{proof}

\begin{center}
 {\bf\S~5. Further Uniqueness Conditions}
\end{center}

The proposed method also applies to exponents $\eta>1$ and yields
another uniqueness condition valid in all dimensions under consideration.

\begin{corollary}\label{weighteddecay}
Let $f\in L^1(K)$ satisfy \eqref{problem} and
$|f(x)|\le C d(x)^s$ almost everywhere in $K^\circ$,
for some $C>0$ and $s\ge0$.
If, with $\eta=1+s/n$, the inequality
\begin{equation}\label{weightedcriterion}
 (1+q^\eta)(1+\rho^\eta)^{n-1}<2,
\end{equation}
holds, then $f=0$ almost everywhere on $K$. If equality holds
in place of the strict inequality in \eqref{weightedcriterion},
the following condition suffices for the same conclusion:
\begin{equation}\label{essentiallittleo}
 \operatorname*{ess\,sup}_{\substack{x\in K^\circ\\
                              d(x)\le\delta}}
 \frac{|f(x)|}{d(x)^s}\longrightarrow0\qquad(\delta\to 0).
\end{equation}
\end{corollary}
\begin{proof}
For $x\in D$, use the quantities $d_i$ from \eqref{weights}.
Since $d(x)=\min_i d_i$, we have
$$d(x)^n\le\prod_i d_i.$$ For $s\ge0$, it follows that
$$d(x)^s\le(\prod_i d_i)^{s/n}.$$ Taking into account the estimate
$d(u)\le d(x)$ for $u\in E_x$, we obtain
\[
 |F(x)|\le C d(x)^s\prod_{i=1}^n d_i
 \le C\left(\prod_{i=1}^n d_i\right)^{1+s/n}
 =C W_\eta(x).
\]
Consequently, $G_\eta(x)\le C$ on $D$.
Condition \eqref{weightedcriterion} is equivalent to the inequality
$A_{n,\eta}<1$. Thus, Lemma~\ref{weighted} gives $F=0$ on $D$.

If $A_{n,\eta}=1$, then by \eqref{essentiallittleo},
for every $\varepsilon>0$ there exists $\delta>0$ such that
$|f(u)|\le\varepsilon d(u)^s$ almost everywhere in the layer
$0<d(u)\le\delta$. When $d(x)\le\delta$, the preceding estimate
holds with $\varepsilon$ in place of~$C$; consequently,
$G_\eta(x)\le\varepsilon$.
This implies \eqref{Lpweight}. Applying the second part of
Lemma~\ref{weighted}, we again obtain $F=0$ on $D$.
In both cases, the desired assertion follows from
Lemma~\ref{primitivelemma}.
\end{proof}

If $f\in C^m(K)$, Lemma~\ref{flat} implies that condition
\eqref{essentiallittleo} holds with $s=m$.
Thus, for functions of finite smoothness, we obtain the following
sufficient condition for uniqueness:
\[
 \left(1+q^{1+m/n}\right)
 \left(1+\rho^{1+m/n}\right)^{n-1}\le2.
\]
Note that, for fixed $n$ and $\alpha$, the left-hand side tends
to one as $m\to\infty$, since $q,\rho\in(0,1)$.

 \begin{center}
 {\bf Funding}
\end{center}

The research by both authors was carried out as part of the state
assignment of the Ministry of Science and Higher Education of the
Russian Federation (project Nos.~FRRE-2026-0015 and FREM-2026-0004).

\textit{Valery V. Volchkov}

\textit{Donetsk State University},

\textit{24 Universitetskaya St., Donetsk 283001};

\textit{Institute of Applied Mathematics and Mechanics},

\textit{74 Rosa Luxemburg St., Donetsk 283048}

https://orcid.org/0009-0006-9953-728X  

e-mail: valeriyvolchkov@gmail.com

\bigskip

\textit{Vitaly V. Volchkov}

\textit{Donetsk State University},

\textit{24 Universitetskaya St., Donetsk 283001};

\textit{Institute of Applied Mathematics and Mechanics},

\textit{74 Rosa Luxemburg St., Donetsk 283048}

https://orcid.org/0000-0003-4274-0034  

 e-mail: volna936@gmail.com

\end{document}